\documentclass[11pt,a4paper]{article}

\usepackage[margin=1in]{geometry}
\usepackage{amsmath,amssymb,amsthm,mathtools}
\usepackage{enumitem}
\usepackage{booktabs}
\usepackage{graphicx}
\usepackage{xcolor}
\usepackage[colorlinks=true,linkcolor=blue!60!black,citecolor=blue!60!black,urlcolor=blue!60!black]{hyperref}

\newtheorem{theorem}{Theorem}[section]
\newtheorem{lemma}[theorem]{Lemma}
\newtheorem{proposition}[theorem]{Proposition}
\newtheorem{corollary}[theorem]{Corollary}
\theoremstyle{definition}
\newtheorem{definition}[theorem]{Definition}
\newtheorem{example}[theorem]{Example}
\newtheorem{assumption}{Assumption}

\theoremstyle{remark}
\newtheorem{remark}[theorem]{Remark}

\numberwithin{equation}{section}

\newcommand{\R}{\mathbb{R}}
\newcommand{\N}{\mathbb{N}}
\newcommand{\E}{\mathbb{E}}

\newcommand{\cQ}{\mathcal{Q}}
\newcommand{\cA}{\mathcal{A}}
\newcommand{\bq}{\mathbf{q}}
\newcommand{\teps}{\tilde{\varepsilon}}
\newcommand{\eps}{{\varepsilon}}
\newcommand{\norm}[1]{\lVert #1\rVert_{\infty}}
\newcommand{\enorm}[1]{\lVert #1\rVert}
\newcommand{\abs}[1]{\lvert #1\rvert}

\title{Weak $\teps$-Equilibria for Time-Inconsistent Control in Continuous-Time}
\author{Jincheng Dong\thanks{School of Mathematics, Shandong University. E-mail: \texttt{dongjincheng@mail.sdu.edu.cn}}\quad\quad Zhenhua Wang\thanks{Zhongtai Securities Institute for Financial Studies, Shandong University. E-mail: \texttt{zhenhuaw@sdu.edu.cn}}\quad\quad Zhou Zhou\thanks{School of Mathematics and Statistics, University of Sydney. E-mail: \texttt{zhou.zhou@sydney.edu.au}}}
\date{}
\date{\today}

\begin{document}
\maketitle

\begin{abstract}
We study time-inconsistent continuous-time Markov decision processes in the framework of Huang and Zhou [Math. Oper. Res. 46 (2021) 428–451]. Our main conceptual contribution is the notion of a weak \(\tilde{\varepsilon}\)-equilibrium, which quantifies the incentive to deviate and provides a criterion for assessing approximate equilibrium strategies arising from numerical or reinforcement learning methods. We apply this notion to time discretization and show that the generator induced by any discrete-time equilibrium with mesh size \(\delta_n\) is a weak \(\tilde{\varepsilon}\)-equilibrium of the original continuous-time problem, with \(\tilde{\varepsilon}=O(\delta_n)\). Under strong concavity of the instantaneous payoff, the rate improves to \(\tilde{\varepsilon}=O(\delta_n^2)\). In a two-state model with pseudo-exponential discounting, numerical results illustrate the first-order rate for a linear payoff and the second-order rate for a quadratic payoff.


\end{abstract}

%======================================================================
\section{Introduction}\label{sec:intro}
%======================================================================

In time-inconsistent stochastic control problems, such as those
with nonexponential discounting, a plan that is optimal today may
no longer be optimal tomorrow. Following Strotz~\cite{Strotz55},
we view the problem as a game among successive selves, each of
whom anticipates the behavior of future selves. In continuous time,
a standard equilibrium condition rules out deviations with a positive
first-order gain \cite{EL10,EP08,BKM17}. A strategy satisfying
this condition is called a weak equilibrium \cite{HZ,HJ20}.

Numerical methods for time-inconsistent problems
often involve time or space discretization
\cite{WangForsyth2011,NguwiPrivault2022,BWW2025}. Reinforcement learning
methods also use time discretization \cite{GuoHuangYu2026}, or entropy
regularization \cite{DaiDongJia2023}.
An equilibrium of the approximating problem may fail to be an
equilibrium of the original problem. How closely does the computed
strategy satisfy the original equilibrium condition?

In this paper, we introduce the notion of a
\emph{weak $\tilde{\varepsilon}$-equilibrium} in continuous time.
Under such a strategy, the current self can gain at most
$\tilde{\varepsilon}\varepsilon+o(\varepsilon)$ by deviating
over a time interval of length $\varepsilon$. Thus, $\tilde{\varepsilon}$
bounds the instantaneous rate of gain from deviation.

We apply this notion to time-inconsistent continuous-time Markov
decision processes in the framework of Huang and Zhou~\cite{HZ}.
Specifically, we show that the generator induced by any discrete-time
equilibrium with mesh size $\delta_n$ is a weak $\teps$-equilibrium
of the original continuous-time problem, with $\teps=O(\delta_n)$.
Under strong concavity of the instantaneous payoff, the rate improves
to $\teps=O(\delta_n^2)$. Importantly, neither bound requires convergence
of the induced generators. In a two-state model with pseudo-exponential
discounting, numerical results illustrate the first-order rate for a
linear payoff and the second-order rate for a quadratic payoff.

Our paper makes a significant conceptual contribution to the theory
of time-inconsistent problems in continuous time. To the best of our
knowledge, we are the first to introduce the notion of a weak
$\teps$-equilibrium, which provides a formulation of approximate
equilibrium in this setting. Extending the notion of approximate
equilibrium to continuous time is subtle because weak equilibrium
is characterized by a first-order condition. In particular, the conventional notion
of $\eps$-equilibrium in classical games and discrete-time
time-inconsistent problems \cite{GanEtAl2023,BWW2023,BWW2025},
which bounds the gain from deviation, does not directly carry over
to this setting. Our formulation addresses this difficulty by
bounding the instantaneous rate of gain from deviation.

The notion of a weak $\teps$-equilibrium is particularly useful
for assessing approximate equilibrium strategies. Numerical and
reinforcement learning methods for continuous-time time-inconsistent
problems often involve discretization and/or entropy
regularization. An equilibrium of the
approximating problem may fail to be an exact equilibrium of the
original problem.

A natural approach to assessing an approximate equilibrium is to
compare it with an exact equilibrium of the underlying problem,
either theoretically \cite{Czichowsky2013,Desmettre2026}
or numerically \cite{NguwiPrivault2022,GuoHuangYu2026}. However,
such a comparison becomes problematic when the original problem
admits multiple equilibria or none at all. Moreover, an equilibrium
of the original problem may not be approximable by equilibria of
the approximating problems, as the equilibrium correspondence
may fail to be lower semicontinuous with respect to model
parameters \cite{Feinstein2022,BWW2023}. Our notion of a weak
$\teps$-equilibrium circumvents these difficulties by directly
quantifying the incentive to deviate, without requiring a
reference equilibrium.

Another important contribution of this paper is to establish convergence
rates for time discretization. Previous studies have established
qualitative convergence results for time-discretized approximations
of continuous-time equilibrium strategies
\cite{Czichowsky2013,HZ,NguwiPrivault2022,BHWZ2025}.
These results provide no theoretical error bounds for assessing
the accuracy of an approximate equilibrium at a fixed mesh size,
which is particularly relevant for numerical implementation.
More recently, Desmettre~\cite{Desmettre2026} establishes first-order
convergence of equilibrium policies and values near a given smooth
continuous-time equilibrium. Our convergence rates address a
different question, namely, how closely a discrete-time equilibrium
satisfies the original continuous-time equilibrium condition.

%Time discretization also plays an important role in deriving
%continuous-time equilibrium equations. Yong~\cite{Yong2012} derives
%the equilibrium HJB equation through a sequence of multiperson
%differential games associated with time partitions, while
%Bj\"ork et al.~\cite{BKM2017} formally derive the extended HJB
%system from the discrete-time equilibrium recursion.

The paper is organized as follows. Section \ref{sec:setting} presents the setup and main results. Section \ref{sec:proof-main} provides the proofs, and Section \ref{sec:numerics} presents the two-state example.

\subsection{Notation}
Denote $\N:=\{0,1,\dotso\}$ and $\N_+:=\{1,2,\dotso\}$. For $v\in\R^N$ let $\abs{v}_1:=\sum_j\abs{v_j}$, $\norm{v}:=\max_j\abs{v_j}$ and $\enorm{v}$ be the
Euclidean norm. For $A\in\R^{N\times N}$, denote $\norm{A}:=\max_i\sum_j\abs{a_{ij}}$. Then for $v,w\in\R^N$ and $A,~B\in\R^{N\times N}$, 
\begin{equation}\label{eq:holder}
  \abs{v\cdot w}\le\norm{v}\,\abs{w}_1,\quad\norm{AB}\le\norm{A}\norm{B},\quad\norm{Av}\le\norm{A}\norm{v}.
\end{equation}

%======================================================================
\section{Setup and Main Results}\label{sec:setting}

In this section, we formulate the continuous-time problem and its discrete-time approximation. We then show that a discrete-time equilibrium is an approximate weak equilibrium of the continuous-time problem. Theorems \ref{thm:main} and \ref{thm:quadratic} present our main results.
%======================================================================

\subsection{The continuous-time problem}
 We follow the continuous-time setting in \cite[Section 2]{HZ}. Let $X=(X_t)_{t\ge0}$ be a time-homogeneous continuous-time Markov chain with values in
$S:=\{1,\dots,N\}$ for some $N\in\N_+$. Its generator $Q\in\R^{N\times N}$ is controlled. We write $Q_i$ for the $i$th row of
$Q$, and the admissible set of $Q_i$ is a set $D_i\subseteq E_i:=\{\bq\in\R^N:\ q_j\ge0 \text{ for } j\ne i,\
q_i=-\sum_{j\ne i}q_j\}$. The control space is
\[
  \cQ:=\{Q\in\R^{N\times N}:\ Q_i\in D_i,\ \forall i\in S\}.
\]
For \(t\geq 0\), \(i\in S\), and \(q\in D_i\), let \(f(t,i,q)\in\mathbb R\) denote the payment rate at time \(t\) when \(X_t=i\) and \(Q_i=q\). Consider the expected payoff
\[
  F(i,Q):=\E_{i,Q}\Big[\int_0^\infty f(t,X_t,Q_{X_t})\,dt\Big],\quad\text{and write}\quad F(Q):=(F(1,Q),\dots,F(N,Q)).
\]
Here $t$ is the time \emph{difference} between the evaluation date and the payment date, which is the source of time inconsistency \cite[Remark~1]{HZ}. For \(Q,Q^*\in\mathcal Q\) and \(\varepsilon>0\), let \(Q\otimes_\varepsilon Q^*\) denote the time-dependent generator defined by
\[
(Q\otimes_\varepsilon Q^*)(t)
=
\begin{cases}
Q, & 0\leq t\leq\varepsilon,\\
Q^*, & t>\varepsilon.
\end{cases}
\]
That is, under $Q\otimes_\varepsilon Q^*$, \(X\) evolves according to \(Q\) until time \(\varepsilon\) and thereafter according to \(Q^*\). The following definition of weak equilibrium is from \cite[Definition~1]{HZ}.

\begin{definition}[weak equilibrium]
$Q^*\in\cQ$ is called a \emph{weak equilibrium} if
\[
  \liminf_{\varepsilon\downarrow0}\frac{F(i,Q^*)-F(i,Q\otimes_\varepsilon Q^*)}{\varepsilon}\ge0,
  \quad\forall\,Q\in\cQ,\ i\in S.
\]
\end{definition}
We introduce the notion of weak $\teps$-equilibrium as follows.
\begin{definition}[weak $\teps$-equilibrium]\label{def:eps}
Let $\teps\ge0$. $Q^*\in\cQ$ is called a \emph{weak $\teps$-equilibrium} if
\begin{equation}\label{eq:eps-eq}
  \liminf_{\varepsilon\downarrow0}\frac{F(i,Q^*)-F(i,Q\otimes_\varepsilon Q^*)}{\varepsilon}\ge-\teps,
  \quad\forall\,Q\in\cQ,\ i\in S .
\end{equation}
\end{definition}
\begin{remark}
When \(\tilde{\varepsilon}=0\), a weak \(\tilde{\varepsilon}\)-equilibrium reduces to a weak equilibrium. Condition \eqref{eq:eps-eq} states that by deviating from \(Q^*\) on \([0,\varepsilon]\), the current self gains at most \(\tilde{\varepsilon}\varepsilon+o(\varepsilon)\) higher. Thus, the instantaneous rate of gain from deviation is at most \(\tilde{\varepsilon}\), and a weak \(\tilde{\varepsilon}\)-equilibrium can be interpreted as an approximate weak equilibrium. The definition extends naturally to time-inconsistent problems with diffusion dynamics or a finite horizon.
\end{remark}
\begin{remark}
The notion of a weak \(\tilde{\varepsilon}\)-equilibrium is particularly useful for assessing approximate equilibrium strategies. Numerical and reinforcement learning methods for continuous-time time-inconsistent problems often involve time or space discretisation, entropy regularisation, or a combination thereof. %An equilibrium of the approximating problem may fail to be an exact equilibrium of the original problem. 
Our notion provides a criterion for assessing how closely an approximate strategy satisfies the original equilibrium condition. This is especially relevant when the original problem admits no equilibrium or multiple equilibria, making direct comparison with an exact equilibrium problematic.
\end{remark}

In this paper, we show that an equilibrium of the time-discretised problem is a weak \(\tilde{\varepsilon}\)-equilibrium of the original continuous-time problem and establish the convergence rate of \(\tilde{\varepsilon}\) in terms of the time step size \(h=\delta_n\). To this end, we adopt the time discretisation scheme in \cite[Section 5.1]{HZ} and formulate the discretised problem as follows.

\subsection{The discretized problems}

Let $(\delta_n)_{n\in\N}$ be mesh sizes with $\delta_n\downarrow0$. For each $n\in\N$ set
\begin{gather*}
  \kappa^n(k,i,\alpha):=f\big(k\delta_n,i,\tilde\alpha^{i,n}\big)\,\delta_n,\quad
  \tilde\alpha^{i,n}:=\tfrac{1}{\delta_n}(\alpha_1,\dots,\alpha_{i-1},\alpha_i-1,\alpha_{i+1},\dots,\alpha_N),\\
  Q^{u,n}:=\tfrac{1}{\delta_n}(u-I),\quad
  \cA^n:=\{u\ \text{transition matrix}:\ Q^{u,n}\in\cQ\}.
\end{gather*}
Since $\tilde u^{\,i,n}_i=Q^{u,n}_i$,
\begin{equation}\label{eq:kappa-f}
  \kappa^n(k,i,u_i)=f\big(k\delta_n,i,Q^{u,n}_i\big)\,\delta_n .
\end{equation}
For $u\in\cA^n$, the map \(u\mapsto Q^{u,n}\) identifies the discrete-time control \(u\) on the grid \(\{0,\delta_n,2\delta_n,\ldots\}\) with the constant generator \(Q^{u,n}\) in continuous time. %For the rest of the paper, we sometimes write \(h:=\delta_n\) to avoid confusion with the discount function \(\delta(\cdot)\).

Let $Y=(Y_k)_{k\ge0}$ denote a discrete-time Markov chain with transition matrix $u$. Denote
\begin{equation}\notag%\label{eq:Hn}
  H^n_i(u):=\E_{i,u}\left[\sum_{k=0}^\infty\kappa^n\big(k+1,Y_k,u_{Y_k}\big)\right]\quad\text{and}\quad
  H^n(u):=(H^n_1(u),\dots,H^n_N(u)).
\end{equation}
%The discretized problem
%$V^n$ is \cite[(52)]{HZ} with $\kappa,\cA$ replaced by $\kappa^n,\cA^n$, and its continuation value is
%\cite[(54),(62)]{HZ}
By \cite[Definition~3 and (61)]{HZ}, we define an equilibrium of the discretized problem as follows.
\begin{definition}
\(u^n\in\mathcal A^n\) is an equilibrium of the $\delta_n$-discretized problem if
\begin{equation}\label{eq:61}
  \kappa^n(0,i,u^n_i)+H^n(u^n)\cdot u^n_i\ \ge\ \kappa^n(0,i,u_i)+H^n(u^n)\cdot u_i,\quad\forall\,i\in S,\ u\in\cA^n.
\end{equation}
\end{definition}

\subsection{Assumptions and main results}

\begin{assumption}\label{A1}
$D_i$ is compact for every $i\in S$. And define
\[
  C:=\sup_{Q\in\cQ}\norm{Q}=\sup_{Q\in\cQ}\max_{i\in S}\abs{Q_i}_1<\infty .
\]
\end{assumption}
We assume w.l.o.g. that $C>0$. %Assumption~\ref{A1} is the compactness assumption of \cite[Theorem~3]{HZ}. 
Since $q_{ii}=-\sum_{j\ne i}q_{ij}$ with $q_{ij}\ge0$ for $j\ne i$,
\begin{equation}\notag%\label{eq:qii}
  \abs{q_{ii}}=\tfrac12\abs{Q_i}_1\le\tfrac C2,\quad\forall\,Q\in\cQ,\ i\in S.
\end{equation}

\begin{assumption}\label{A2}
For each $i\in S$ and $\bq\in D_i$, $f(\cdot,i,\bq)\in C^1([0,\infty))$, and there exist measurable
$\theta,\psi:[0,\infty)\to[0,\infty)$ such that $\theta$ is nonincreasing, and
\begin{equation*} 
\begin{cases}
  \abs{f(t,i,\bq)}\le\theta(t),\quad\abs{f_t(t,i,\bq)}\le\psi(t),\quad\forall\,t\ge0,\ i\in S,\ \bq\in D_i,\\
\int_0^\infty(1+t)\,\theta(t)\,dt<\infty,\quad\int_0^\infty\psi(t)\,dt<\infty .
\end{cases}
\end{equation*}
\end{assumption}

\begin{example}[nonexponential discounting]\label{ex:discount}
Let $f(t,i,\bq)=\delta(t)\,g(i,\bq)$ as in \cite[(9)]{HZ}, where $\delta:[0,\infty)\to[0,1]$ is $C^1$
and strictly decreasing with $\delta(0)=1$, %$\delta(\infty)=0$ (and thus $\int_0^\infty\abs{\delta'(t)}dt=1$), 
and $\norm{g}:=\sup\{\abs{g(i,\bq)}:i\in S,\bq\in D_i\}<\infty$.
Then we can take $\theta=\norm{g}\,\delta$ and $\psi=\norm{g}\,\abs{\delta'}$. In this case,
Assumption~\ref{A2} reduces to $\int_0^\infty(1+t)\delta(t)\,dt<\infty$.  This covers
\begin{itemize}[leftmargin=2em]
  \item[(a)] the pseudo-exponential discount function $\delta(t)=\lambda e^{-\rho t}+(1-\lambda)e^{-\rho' t}$ with $\rho,\rho'>0$.
        %of \cite[(38)]{HZ}, provided $\rho,\rho'>0$.% (\cite{HZ} allows $\rho,\rho'\ge0$); here
        %$\int_0^\infty\delta=\lambda/\rho+(1-\lambda)/\rho'$ and
        %$\int_0^\infty t\delta=\lambda/\rho^2+(1-\lambda)/\rho'^2$;
  \item[(b)] the generalized hyperbolic $\delta(t)=(1+\gamma t)^{-k}$ with $\gamma>0$ and $k>2$.%
       % \cite[Remark~4]{HZ} only needs $k>1$; the extra moment is the price of an explicit rate (see
       % Remark~\ref{rem:moment}).
\end{itemize}
\end{example}
Below are the main results of the paper.

\begin{theorem}[discrete-time equilibria are weak $O(\delta_n)$-equilibria]\label{thm:main}
Let Assumptions \ref{A1}, \ref{A2} hold. Let $n\in\N$ with $C\delta_n\le1$, and let $u^n\in\cA^n$ be an equilibrium of the $\delta_n$-discretized problem. Then $Q^{u^n,n}$ is a weak $\teps$-equilibrium of the continuous-time
problem, where
\begin{equation}\label{eq:K}
\teps=2CK\,\delta_n,\quad\text{with}\quad K:=\int_0^\infty\psi(t)\,dt+\frac e2\,C^2\int_0^\infty t\,\theta(t)\,dt+C\int_0^\infty\theta(t)\,dt.
\end{equation}

%Explicitly, for all $i\in S$ and $Q\in\cQ$,
%\begin{equation}\label{eq:main}
%  \lim_{\varepsilon\downarrow0}\frac{F(i,Q^n)-F(i,Q\otimes_\varepsilon Q^n)}{\varepsilon}
%  =\Gamma^{Q^n}(Q^n_i)-\Gamma^{Q^n}(Q_i)\ \ge\ -2CK\,\delta_n .
%\end{equation}
\end{theorem}

Note that Theorem~\ref{thm:main} requires neither the convexity of $D_i$, nor the concavity or continuity of $f$ in $\bq$, nor convergence of $(Q^n)$. We may strengthen the result when $f$ is strongly concave. Recall the definition of strongly concave functions as follows.

\begin{definition}\label{def:strong}
Let $D\subseteq\R^N$ be convex and $\mu>0$. A function $\phi:D\to\R$ is said to be $\mu$-strongly concave
(w.r.t. $\enorm{\cdot}$) if, for all $\bq,\bq'\in D$ and $t\in[0,1]$,
\[
  \phi\big(t\bq+(1-t)\bq'\big)\ge t\phi(\bq)+(1-t)\phi(\bq')+\tfrac\mu2\,t(1-t)\enorm{\bq-\bq'}^2.
\]
\end{definition}

\begin{theorem}[second-order rate under strong concavity]\label{thm:quadratic}
In the setting of Theorem~\ref{thm:main}, assume in addition that every $D_i$ is convex and that
$f(0,i,\cdot)$ is $\mu$-strongly concave on $D_i$ for some $\mu>0$ and all $i\in S$. Then $Q^{u^n,n}$ is a weak $\teps$-equilibrium of the continuous-time
problem, where
\begin{equation}\notag
  \teps=NK^2\delta_n^2/(2\mu),\quad\text{with $K$ given in \eqref{eq:K}}.
\end{equation}
%
%
%\[
%  \Gamma^{Q^n}(Q^n_i)-\Gamma^{Q^n}(Q_i)\ge-\frac{NK^2}{2\mu}\,\delta_n^2
%  \quad\forall\,(i,Q)\in S\times\cQ,
%\]
%that is, $Q^n$ is a weak $\teps$-equilibrium with $\teps=NK^2\delta_n^2/(2\mu)$.
\end{theorem}

Letting $\delta_n\downarrow0$ in Theorem~\ref{thm:main} recovers the convergence theorem of
\cite{HZ}.

\begin{corollary}\label{cor:thm5}
Let Assumptions \ref{A1}, \ref{A2} hold. Assume for each $t\ge0$ and $i\in S$, the map $\bq\mapsto f(t,i,\bq)$ is continuous on $D_i$. Suppose that, along a subsequence, $u^n\in\cA^n$ is an equilibrium of the associated discretized problem
and $Q^{u^n,n}\to Q^*$. Then $Q^*\in\cQ$ and $Q^*$ is a weak equilibrium.
\end{corollary}

\section{Proof of results in Section 2}\label{sec:proof-main}

The following result is from \cite[Lemma~1]{HZ}.

\begin{lemma}\label{lem:hz-hyp}
Under Assumption \ref{A2}, for $i\in S$ and $Q,Q^*\in\cQ$, as $\varepsilon\downarrow0$,
\begin{equation}\notag%\label{eq:22}
  \frac{F(i,Q^*)-F(i,Q\otimes_\varepsilon Q^*)}{\varepsilon}
  =\Gamma^{Q^*}(Q^*_i)-\Gamma^{Q^*}(Q_i)+o(1),
\end{equation}
where
\begin{equation}\label{eq:Gamma}
  \Gamma^{Q^*}(Q_i):=f(0,i,Q_i)+Q_i\cdot F(Q^*).
\end{equation}
\end{lemma}

Lemma~\ref{lem:hz-hyp} immediately gives the analogue of \cite[Theorem~1]{HZ}, which provides a characterization of weak $\teps$-equilibria.

\begin{proposition}\label{prop:char}
Let Assumption \ref{A2} hold and $\teps\ge0$. Then $Q^*\in\cQ$ is a weak $\teps$-equilibrium if and only if
\begin{equation}\label{eq:char}
  \Gamma^{Q^*}(Q^*_i)\ge\Gamma^{Q^*}(Q_i)-\teps,\quad\forall\,(i,Q)\in S\times\cQ .
\end{equation}
%In particular, the smallest such $\teps$ is
%\begin{equation}\label{eq:eps-min}
%  \teps(Q^*):=\max_{i\in S}\ \sup_{Q\in\cQ}\big[\Gamma^{Q^*}(Q_i)-\Gamma^{Q^*}(Q^*_i)\big]^+ .
%\end{equation}
\end{proposition}

It is easy to show the following lemma and we omit its proof.

\begin{lemma}\label{lem:admissible}
Let Assumption \ref{A1} hold and $C\delta_n\le2$. For every $Q\in\cQ$, the matrix $I+\delta_nQ$ is a transition
matrix and $Q^{I+\delta_nQ,\,n}=Q$. Hence $\cA^n=\{I+\delta_nQ:\ Q\in\cQ\}$.
\end{lemma}

%We write $Q^n:=Q^{u^n,n}\in\cQ$. The map $u\mapsto Q^{u,n}$ is how a discrete-time control is
%transferred to continuous time: the agent using $u^n$ on the grid $\{0,\delta_n,2\delta_n,\dots\}$ is
%identified with the agent using the constant generator $Q^n$. Since $S$ is finite, no spatial
%discretization is involved. To avoid a clash with the discount function $\delta(\cdot)$ of \cite[(9)]{HZ}, in proofs we write
%$h:=\delta_n$ for the mesh.

For $u^n\in\cA^n$ we write $Q^n:=Q^{u^n,n}\in\cQ$ when there is no confusion. The following provides an equivalent characterization of the discrete-time equilibrium condition \eqref{eq:61}.
\begin{lemma}\label{lem:disc-foc}
Let Assumption~\ref{A1} hold and $C\delta_n\le2$. Then $u^n\in\cA^n$ is an equilibrium of the $\delta_n$-discretized problem if and only if
\begin{equation}\label{eq:disc-foc}
  f(0,i,Q^n_i)+H^n(u^n)\cdot Q^n_i\ \ge\ f(0,i,Q_i)+H^n(u^n)\cdot Q_i,\quad\forall\,(i,Q)\in S\times\cQ,
\end{equation}
i.e., $Q^n_i$ maximizes $\bq\mapsto f(0,i,\bq)+H^n(u^n)\cdot\bq$ over $D_i$.
\end{lemma}

\begin{proof}
By Lemma~\ref{lem:admissible}, the
matrices $u\in\cA^n$ are exactly $u=I+\delta_nQ$ with $Q\in\cQ$. By
\eqref{eq:kappa-f}, $\kappa^n(0,i,u_i)=f(0,i,Q_i)\delta_n$ and $\kappa^n(0,i,u^n_i)=f(0,i,Q^n_i)\delta_n$.
Substituting into \eqref{eq:61} gives
\[
  f(0,i,Q^n_i)\delta_n+H^n_i(u^n)+\delta_nH^n(u^n)\cdot Q^n_i\ \ge\
  f(0,i,Q_i)\delta_n+H^n_i(u^n)+\delta_nH^n(u^n)\cdot Q_i,
\]
from which we can see that \eqref{eq:61} and \eqref{eq:disc-foc} are
equivalent.
\end{proof}

By \eqref{eq:Gamma}--\eqref{eq:disc-foc}, given an equilibrium \(u^n\in\mathcal A^n\) of the discretized problem, the key to showing that the associated \(Q^n\in\mathcal Q\) is a weak \(\tilde{\varepsilon}\)-equilibrium is to bound the discretization error \(\|F(Q_n)-H^n(u^n)\|_\infty\). We summarize this observation in the following result.

\begin{proposition}\label{prop:reduction}
Let Assumption \ref{A1} hold and $C\delta_n\le2$. If $u^n\in\cA^n$ is an equilibrium of the discretized problem, then for all
$(i,Q)\in S\times\cQ$,
\begin{equation}\label{eq:split}
  \Gamma^{Q^n}(Q^n_i)-\Gamma^{Q^n}(Q_i)=B^n_i(Q)+\big(F(Q^n)-H^n(u^n)\big)\cdot(Q^n_i-Q_i),
\end{equation}
where
\[
  B^n_i(Q):=\Big[f(0,i,Q^n_i)+H^n(u^n)\cdot Q^n_i\Big]-\Big[f(0,i,Q_i)+H^n(u^n)\cdot Q_i\Big]\ \ge\ 0,
\]
and consequently
\begin{equation}\notag%\label{eq:reduction}
  \Gamma^{Q^n}(Q^n_i)-\Gamma^{Q^n}(Q_i)\ \ge\ -2C\,\norm{F(Q^n)-H^n(u^n)} .
\end{equation}
\end{proposition}

\begin{proof}
\eqref{eq:split} follows from \eqref{eq:Gamma}, and $B^n_i(Q)\ge0$ by Lemma~\ref{lem:disc-foc}. By \eqref{eq:holder}
and Assumption \ref{A1},
\[
  \big|\big(F(Q^n)-H^n(u^n)\big)\cdot(Q^n_i-Q_i)\big|
  \le\norm{F(Q^n)-H^n(u^n)}\big(\abs{Q^n_i}_1+\abs{Q_i}_1\big)\le2C\,\norm{F(Q^n)-H^n(u^n)} .\qedhere
\]
\end{proof}

Proposition~\ref{prop:reduction} indicates that $Q^n$ is a weak $\hat\eps$-equilibrium with $\hat\eps:=2C\sup_u\,\norm{F(Q^{u,n})-H^n(u)}$. We therefore focus on deriving a uniform bound on \(\|F(Q^{u,n})-H^n(u)\|_\infty\). To this end, recall that a matrix $P\in\R^{N\times N}$ is said to be \emph{stochastic} if $p_{ij}\ge0$ and every row sums to one. We have the following auxiliary result.

\begin{lemma}\label{lem:matrix}
Suppose Assumption \ref{A1} holds. Let $Q\in\cQ$, $h\in(0,1/C]$ and $u:=I+hQ$.
The matrices $u$ and $e^{tQ}$, $t\ge0$, are stochastic and have infinity norm one.
Moreover, for all $k\in\N$ and $t\in[kh,(k+1)h]$,
\begin{equation}\label{eq:matrix-err}
  \norm{u^k-e^{tQ}}\le\frac e2\,C^2(kh)\,h+Ch .
\end{equation}
\end{lemma}

\begin{proof}
The matrix $u$ is stochastic since $-q_{ii}\le C/2$ and $h\le1/C$, and $e^{tQ}$ is
the transition matrix of the chain with generator $Q$. Every stochastic matrix has infinity norm one,
and products of stochastic matrices are stochastic.

Since $\frac{d}{dr}e^{rQ}=Qe^{rQ}$, we have $e^{sQ}-I=\int_0^sQe^{rQ}\,dr$ for $s\ge0$.
Using $\norm{Q}\le C$ and $\norm{e^{rQ}}=1$, we obtain
\begin{equation}\label{eq:lm36.0}
\norm{e^{sQ}-I}\le\int_0^s\norm{Q}\norm{e^{rQ}}\,dr\le Cs.
\end{equation}
Notice that $e^{hQ}-u=\sum_{m\ge2}(hQ)^m/m!$. With $x:=Ch\in(0,1]$ and
$(m+2)!\ge2\,m!$,
\begin{equation}\label{eq:lm36.1}
  \norm{u-e^{hQ}}\le\sum_{m\ge2}\frac{x^m}{m!}=x^2\sum_{m\ge0}\frac{x^m}{(m+2)!}
  \le\frac{x^2}{2}\sum_{m\ge0}\frac{x^m}{m!}=\frac{x^2e^x}{2}\le\frac e2\,C^2h^2 .
\end{equation}
For $k\ge1$, the telescoping identity
$u^k-e^{khQ}=\sum_{m=0}^{k-1}u^m(u-e^{hQ})e^{(k-1-m)hQ}$, 
$\norm{u^m}=\norm{e^{(k-1-m)hQ}}=1$ and \eqref{eq:lm36.1} give
\begin{equation}\label{eq:matrix-grid}
  \norm{u^k-e^{khQ}}\le k\norm{u-e^{hQ}}\le\frac e2\,C^2(kh)\,h,\quad k\in\N,
\end{equation}
where the case $k=0$ is immediate.

Finally, for $t\in[kh,(k+1)h]$, let $s:=t-kh\in[0,h]$. By \eqref{eq:lm36.0},
$\norm{e^{khQ}-e^{tQ}}=\norm{e^{khQ}(I-e^{sQ})}\le\norm{I-e^{sQ}}\le Cs\le Ch$.
This together with \eqref{eq:matrix-grid} and the triangle inequality proves \eqref{eq:matrix-err}.
\end{proof}
%
%\begin{remark}
%The one-step estimate in the proof of Lemma~\ref{lem:matrix} shows that the local
%error is $O(h^2)$, and the global error after $k$ steps is at most
%$k$ times the local error. It is the quantitative counterpart of the estimate
%$((\tilde u^n)^k)_{ij}=((u^n)^k)_{ij}+k\cdot o(\delta_n)(1+o(\delta_n))^k$ in the proof of
%\cite[Lemma~3]{HZ} (Appendix~B.2 there).
%\end{remark}

Recall $K$ given by \eqref{eq:K}. The following provides a uniform bound on \(\|F(Q^{u,n})-H^n(u)\|_\infty\).

\begin{proposition}[value-function error]\label{prop:key}
Let Assumptions \ref{A1}, \ref{A2} hold and $C\delta_n\le1$. Then for any $Q\in\cQ$,
$u:=I+\delta_nQ\in\cA^n$ and $i\in S$,
\begin{equation}\notag%\label{eq:key}
\big|H^n_i(u)-F(i,Q)\big|\le K\,\delta_n ,
\end{equation}
\end{proposition}

\begin{proof}
Write $h:=\delta_n$ and for $j\in S$, $f_j(t):=f(t,j,Q_j)$. We have that
\begin{equation}\notag%\label{eq:H-rep}
\begin{aligned}
  H^n_i(u)&=\sum_{k=0}^\infty\E_{i,u}\Big[\kappa^n\big(k+1,Y_k,u_{Y_k}\big)\Big]
  =\sum_{k=0}^\infty h\sum_{j\in S}(u^k)_{ij}\,f_j\big((k+1)h\big)\\
  &=\sum_{k=0}^\infty\int_{kh}^{(k+1)h}\sum_{j\in S}(u^k)_{ij}\,f_j\big((k+1)h\big)\,dt,
\end{aligned}
\end{equation}
and
\begin{equation}\notag%\label{eq:F-rep}
  F(i,Q)=\int_0^\infty\sum_{j\in S}(e^{tQ})_{ij}\,f_j(t)\,dt
  =\sum_{k=0}^\infty\int_{kh}^{(k+1)h}\sum_{j\in S}(e^{tQ})_{ij}\,f_j(t)\,dt .
\end{equation}
As a result,
\begin{equation}\label{eq:decomp}
  H^n_i(u)-F(i,Q)=\sum_{k=0}^\infty\int_{kh}^{(k+1)h}\big[M_k(t)+T_k(t)\big]\,dt,
\end{equation}
where for $t\in[kh,(k+1)h]$,
\[
  M_k(t):=\sum_{j\in S}\big(u^k-e^{tQ}\big)_{ij}\,f_j\big((k+1)h\big),\quad
  T_k(t):=\sum_{j\in S}(e^{tQ})_{ij}\Big(f_j\big((k+1)h\big)-f_j(t)\Big).
\]

First we consider the $T_k$ term. For $t\in[kh,(k+1)h]$ and $j\in S$,
$\abs{f_j((k+1)h)-f_j(t)}=\big|\int_t^{(k+1)h}f_j'(s)\,ds\big|\le\int_{kh}^{(k+1)h}\psi(s)\,ds$.
Since $e^{tQ}$ is stochastic by Lemma~\ref{lem:matrix} and $T_k(t)$ is a convex combination of such
differences, we have $\abs{T_k(t)}\le\int_{kh}^{(k+1)h}\psi(s)\,ds$. Therefore,
\begin{equation}\label{eq:T-bound}
  \sum_{k=0}^\infty\int_{kh}^{(k+1)h}\abs{T_k(t)}\,dt
  \le h\sum_{k=0}^\infty\int_{kh}^{(k+1)h}\psi(s)\,ds=h\int_0^\infty\psi(s)\,ds .
\end{equation}

Next, consider the $M_k$ term. By \eqref{eq:holder} and \eqref{eq:matrix-err},
\begin{equation}\label{e1}
  \abs{M_k(t)}\le\norm{u^k-e^{tQ}}\,\theta\big((k+1)h\big)
  \le\Big[\frac e2\,C^2(kh)\,h+Ch\Big]\theta\big((k+1)h\big),\quad \forall  t\in[kh,(k+1)h].
\end{equation}
As $\theta$ is nonincreasing, for $t\in[kh,(k+1)h]$ we have $\theta((k+1)h)\le\theta(t)$ and
$kh\le t$. Hence,
\[
  (kh)\,h\,\theta\big((k+1)h\big)\le\int_{kh}^{(k+1)h}t\,\theta(t)\,dt .
\]
This together with \eqref{e1} and  $\sum_{k=0}^\infty h\,\theta\big((k+1)h\big)\le\int_0^\infty\theta(t)\,dt$ implies that
\begin{equation}\label{eq:M-bound}
  \sum_{k=0}^\infty\int_{kh}^{(k+1)h}\abs{M_k(t)}\,dt
  \le h\Big[\frac e2\,C^2\int_0^\infty t\,\theta(t)\,dt+C\int_0^\infty\theta(t)\,dt\Big].
\end{equation}
Then the result follows from \eqref{eq:decomp}, \eqref{eq:T-bound} and \eqref{eq:M-bound}.
\end{proof}
%
%\begin{remark}[comparison with {\cite[Lemma~3]{HZ}}]\label{rem:lemma3}
%\cite[Lemma~3]{HZ} proves $H^n_i(u^n)\to F(i,Q^*)$ whenever $Q^n\to Q^*$, by splitting the error into
%three terms. $I^n_1$ compares $(u^n)^k$ with $e^{k\delta_nQ^n}$ at the grid points. $I^n_2$ compares
%the Riemann sum $\sum_k f((k+1)\delta_n,X_{k\delta_n},\cdot)\delta_n$ with the integral
%$\int f(t,X_t,\cdot)\,dt$; it contains both the time shift and the jumps of $X$ inside
%$(k\delta_n,(k+1)\delta_n]$. $I^n_3=\abs{F(i,Q^n)-F(i,Q^*)}$. Our decomposition cuts differently.
%$M_k$ compares $u^k$ with $e^{tQ}$ at the off-grid time $t$, so it contains $I^n_1$ (the first term
%in \eqref{eq:matrix-err}) \emph{and} the intra-interval jump part of $I^n_2$ (the term $Ch$ in
%\eqref{eq:matrix-err}). $T_k$ is the pure time-shift part of $I^n_2$. Proposition~\ref{prop:key}
%upgrades $I^n_1+I^n_2$ from $o(1)$ to an explicit $O(\delta_n)$, uniformly over $\cQ$. The term $I^n_3$
%does not arise, because $H^n(u^n)$ and $F(Q^n)$ are compared at the \emph{same} $n$.
%\end{remark}

\begin{proof}[\bf Proof of Theorem~\ref{thm:main}]
The result is implied by Propositions \ref{prop:char}, \ref{prop:reduction} and \ref{prop:key}.
\end{proof}

Next, we establish the following result in preparation for the proof of Theorem~\ref{thm:quadratic}.

\begin{lemma}\label{lem:strong-max}
Let $D\subseteq\R^N$ be convex and $\phi:D\to\R$ be $\mu$-strongly concave. If $\bq^*$ maximizes $\phi$
over $D$, then $\phi(\bq^*)-\phi(\bq)\ge\frac\mu2\enorm{\bq-\bq^*}^2$ for all $\bq\in D$.
\end{lemma}

\begin{proof}
Fix $\bq\in D$ and $t\in(0,1)$. Then $t\bq^*+(1-t)\bq\in D$, and
\[
  \phi(\bq^*)\ge\phi\big(t\bq^*+(1-t)\bq\big)\ge t\phi(\bq^*)+(1-t)\phi(\bq)+\tfrac\mu2\,t(1-t)\enorm{\bq^*-\bq}^2 .
\]
This gives
$\phi(\bq^*)-\phi(\bq)\ge\frac\mu2\,t\enorm{\bq-\bq^*}^2$. The result follows by letting $t\uparrow1$.
\end{proof}

\begin{proof}[\bf Proof of Theorem~\ref{thm:quadratic}]
We fix $(i,Q)$ and set $d:=\enorm{Q_i-Q^n_i}$. The map $\bq\mapsto f(0,i,\bq)+H^n(u^n)\cdot\bq$ is
$\mu$-strongly concave on the convex set $D_i$ and is
maximized at $Q^n_i$ by Lemma~\ref{lem:disc-foc}. By Lemma~\ref{lem:strong-max}, the term
$B^n_i(Q)$ in \eqref{eq:split} satisfies $B^n_i(Q)\ge\frac\mu2d^2$. Noticing 
$\enorm{v}\le\sqrt N\norm{v}$ for $v\in\R^N$, by Proposition~\ref{prop:key} we have that
\[
  \big|\big(F(Q^n)-H^n(u^n)\big)\cdot(Q^n_i-Q_i)\big|\le\enorm{F(Q^n)-H^n(u^n)}\,d\le\sqrt N\,K\delta_n\,d .
\]
Therefore, by \eqref{eq:split},
\[
  \Gamma^{Q^n}(Q^n_i)-\Gamma^{Q^n}(Q_i)\ge\frac\mu2d^2-\sqrt N K\delta_n\,d
  =\frac\mu2\Big(d-\frac{\sqrt N\,K\delta_n}{\mu}\Big)^2-\frac{NK^2\delta_n^2}{2\mu}
  \ge-\frac{NK^2\delta_n^2}{2\mu}.\qedhere
\]
\end{proof}

\begin{proof}[\bf Proof of Corollary~\ref{cor:thm5}]
By Proposition \ref{prop:char}, for any $(i,Q)\in S\times\cQ$,
\[
  f(0,i,Q^n_i)+Q^n_i\cdot F(Q^n)\ \ge\ f(0,i,Q_i)+Q_i\cdot F(Q^n)-2CK\delta_n .
\]
We know that $\bq\mapsto f(0,i,\bq)$ is continuous and $F(Q^n)\to F(Q^*)$ by \cite[Appendix~A.4]{HZ}. Then letting $n\to\infty$ gives $\Gamma^{Q^*}(Q^*_i)\ge\Gamma^{Q^*}(Q_i)$ for all
$(i,Q)$, and thus $Q^*$ is a weak equilibrium.
\end{proof}

%======================================================================
\section{Two-state examples with pseudo-exponential discounting}\label{sec:numerics}
%======================================================================

We use the two-state model of \cite[Section~4]{HZ}. Let $S=\{1,2\}$ and write $Q\sim(a,b)$ for the
generator with rows $Q_1=(-a,a)$ and $Q_2=(b,-b)$. Let
$$f(t,1,(-a,a))=\delta(t)g_1(a)\quad\text{and}\quad f(t,2,(b,-b))=\delta(t)g_2(b),$$
where $\delta$ is a pseudo-exponential discount function given in Example \ref{ex:discount}(a) with $\lambda=\frac12$, $\rho=1$, $\rho'=2$. We will work on a compact control set characterized by $(a,b)$.

By \cite[(39)]{HZ}, we have
$$F(1,Q)-F(2,Q)=w(a+b)\,\big(g_1(a)-g_2(b)\big)\quad\text{with}\quad
  w(s):=\frac{\lambda}{\rho+s}+\frac{1-\lambda}{\rho'+s}.$$
We can also compute that
$H^n_1(u)-H^n_2(u)=w_n(a+b)\,\big(g_1(a)-g_2(b)\big)$
with
\[
  w_n(s):=\delta_n\sum_{k\ge0}\delta\big((k+1)\delta_n\big)(1-s\delta_n)^k
  =\frac{\lambda\,\delta_n}{e^{\rho\delta_n}-1+s\delta_n}+\frac{(1-\lambda)\,\delta_n}{e^{\rho'\delta_n}-1+s\delta_n}.
\]
Since $e^x-1>x$ for $x>0$, we have $w_n<w$. A second-order Taylor expansion of $e^{\rho\delta_n}$ gives
\begin{equation}\label{eq:w-gap}
  w(s)-w_n(s)=\beta(s)\,\delta_n+O(\delta_n^2),\quad\text{with}\quad
  \beta(s):=\frac{\lambda\rho^2}{2(\rho+s)^2}+\frac{(1-\lambda)\rho'^2}{2(\rho'+s)^2}>0,
\end{equation}
locally uniformly in $s\ge0$.

Denote $\Delta_n:=w(a_n+b_n)(g_1(a_n)-g_2(b_n))$. By \eqref{eq:Gamma}, for
$Q^n\sim(a_n,b_n)$,
\[
  \Gamma^{Q^n}(Q_1)=g_1(a)-a\,\Delta_n,\quad\Gamma^{Q^n}(Q_2)=g_2(b)+b\,\Delta_n .
\]
Similarly, for the right-hand-side of the discrete equilibrium condition \eqref{eq:disc-foc}, we replace $\Delta_n$ in the above with $\Delta^H_n:=w_n(a_n+b_n)(g_1(a_n)-g_2(b_n))$, that is,
$$f(0,1,Q_1)+H^n(u^n)\cdot Q_1=g_1(a)-a\,\Delta_n^H,\quad f(0,2,Q_2)+H^n(u^n)\cdot Q_2=g_2(b)+b\,\Delta_n^H.$$
We will compute the smallest $\teps$, i.e., $\teps(Q^n):=\max_{i\in S}\ \sup_{Q\in\cQ}\big[\Gamma^{Q^n}(Q_i)-\Gamma^{Q^n}(Q^n_i)\big]^+ .$

\begin{example}[linear payoff]\label{ex:A}
Let $g_1(a)=-ca$ with $c=0.52$ and $a\in[0,\bar a]$, $\bar a=4$, and let $D_2=\{(b_0,-b_0)\}$ with
$b_0=\frac12$ and $g_2(b_0)=1$. Then $\Gamma^{Q^n}(Q_1)$ is affine in $a$ with slope
$\sigma(a_n):=-c+w(a_n+b_0)(ca_n+1)$. The discrete slope is
$\sigma^H(a_n):=-c+w_n(a_n+b_0)(ca_n+1)$. For each mesh in Table~\ref{tab:rates}, we use
bisection on $[0,\bar a]$ to find an interior root $a_n$ of $\sigma^H$.
At such a root, $Q^n\sim(a_n,b_0)$ satisfies the discrete equilibrium conditions and
\[
  \sigma(a_n)=\big(w-w_n\big)(a_n+b_0)\,(ca_n+1)>0,\quad
  \teps_n=(\bar a-a_n)\,\sigma(a_n).
\]
The best deviation at state~1 is the endpoint $\bar a$, and state~2 admits no deviation.
The continuous slope vanishes at $a^*=\frac54$. If a sequence of interior roots $a_n$ converges
to $a^*$ as $\delta_n\downarrow0$, then \eqref{eq:w-gap} yields
\[
  \lim_{n\to\infty}\frac{\teps_n}{\delta_n}=\kappa:=\beta(a^*+b_0)\,(ca^*+1)\,(\bar a-a^*)\approx0.4727>0 .
\]
\end{example}

\begin{example}[strongly concave payoff: second order]\label{ex:B}
Let $g_1(a)=-a^2$ and $g_2(b)=2-(1-b)^2$ with $a,b\in[0,2]$, as in \cite[Examples~1 and~5]{HZ}
restricted to a compact set. In terms of $\bq=(-a,a)$ we have $\enorm{\bq}^2=2a^2$, so
$g_1=-\frac12\enorm{\bq}^2$, and similarly for $g_2$. Hence $f(0,i,\cdot)$ is $1$-strongly concave on
$D_i$, and Theorem~\ref{thm:quadratic} applies with $\mu=1$. At an interior discrete equilibrium the
first-order conditions $-2a_n=\Delta^H_n$ and $2(1-b_n)=-\Delta^H_n$ give $a_n+b_n=1$. Hence
$g_1(a_n)-g_2(b_n)=-2$, $a_n=w_n(1)$ and $b_n=1-w_n(1)$. The continuous-time equilibrium is
$a^*=w(1)=\frac5{12}$, $b^*=\frac7{12}$, as in \cite[Example~1]{HZ}. At $Q^n$ we have
$\Delta_n=-2w(1)$. The maximizers of $\Gamma^{Q^n}(Q_1)$ and $\Gamma^{Q^n}(Q_2)$ are $a=w(1)$ and
$b=1-w(1)$, and both gains equal $(w(1)-w_n(1))^2$. Thus
\[
  \teps_n=\big(w(1)-w_n(1)\big)^2=\beta(1)^2\delta_n^2+O(\delta_n^3),\quad\beta(1)=\tfrac{25}{144},\quad
  \beta(1)^2\approx0.030141 .
\]
\end{example}

\begin{table}[t]
\centering
\footnotesize
\setlength{\tabcolsep}{4pt}
\begin{tabular}{c ccc ccc}
\toprule
 & \multicolumn{3}{c}{Example~\ref{ex:A} (linear)} & \multicolumn{3}{c}{Example~\ref{ex:B} (strongly concave)}\\
\cmidrule(lr){2-4}\cmidrule(lr){5-7}
$\delta_n$ & $\teps_n$ & $\teps_n/\delta_n$ & order & $\teps_n$ & $\teps_n/\delta_n^2$ & order\\
\midrule
$4.0\times10^{-2}$  & $3.8851\times10^{-2}$ & 0.9713 & ---   & $4.8329\times10^{-5}$  & 0.030206 & ---\\
$1.0\times10^{-2}$  & $6.0475\times10^{-3}$ & 0.6048 & 1.342 & $3.0158\times10^{-6}$  & 0.030158 & 2.001\\
$2.5\times10^{-3}$  & $1.2658\times10^{-3}$ & 0.5063 & 1.128 & $1.8841\times10^{-7}$  & 0.030145 & 2.000\\
$6.25\times10^{-4}$ & $3.0070\times10^{-4}$ & 0.4811 & 1.037 & $1.1774\times10^{-8}$  & 0.030142 & 2.000\\
$1.5625\times10^{-4}$ & $7.4185\times10^{-5}$ & 0.4748 & 1.010 & $7.3587\times10^{-10}$ & 0.030141 & 2.000\\
\midrule
reference & & $\kappa\approx0.4727$ & 1 & & $\beta(1)^2\approx0.030141$ & 2\\
\bottomrule
\end{tabular}
\caption{Smallest admissible $\teps$ for the discrete-time equilibria in Examples~\ref{ex:A}
and~\ref{ex:B}. ``Order'' is $\log(\teps_{n-1}/\teps_n)/\log(\delta_{n-1}/\delta_n)$.}
\label{tab:rates}
\end{table}

\begin{figure}[t]
\centering
\includegraphics[width=0.62\textwidth]{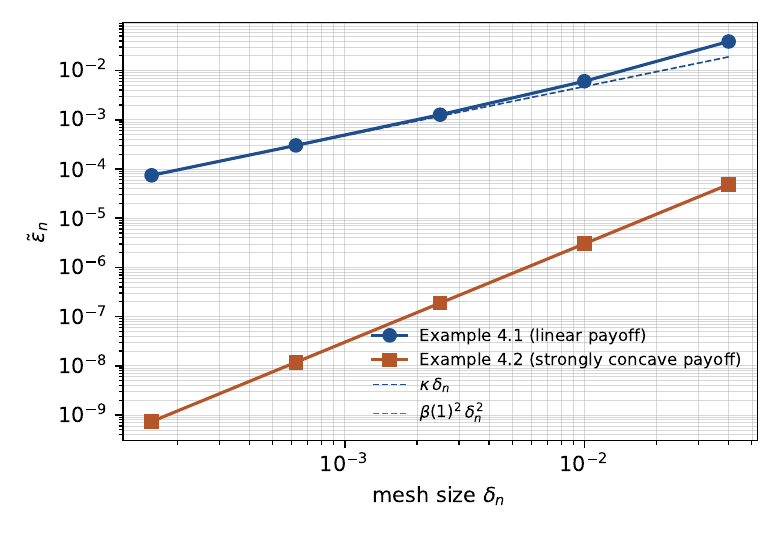}
\caption{$\teps_n$ against $\delta_n$ on log--log axes, with the reference lines
$\kappa\delta_n$ and $\beta(1)^2\delta_n^2$ (dashed).}
\label{fig:rates}
\end{figure}

Table~\ref{tab:rates} and Figure~\ref{fig:rates} report $\teps_n$ for
$\delta_n=0.04\cdot4^{-m}$, $m=0,\dots,4$.
In Example~\ref{ex:A}, the observed order on the two finest meshes is $1.010$, consistent with
the first-order bound in Theorem~\ref{thm:main}. In Example~\ref{ex:B}, the positive coefficient
$\beta(1)^2$ shows that the second-order bound in Theorem~\ref{thm:quadratic} is sharp.
The explicit constants $2CK$ and $NK^2/(2\mu)$ are conservative.
In Example~\ref{ex:A}, $C=8$, $\norm{g}=2.08$, and \eqref{eq:K} gives
$K\approx128$, so $2CK\approx2.0\times10^3$, compared with $\kappa\approx0.47$. The gap comes mainly
from the worst-case bound in \eqref{eq:matrix-grid}, which ignores the averaging that
takes place in $M_k$.

The mechanism is transparent from \eqref{eq:split}. The error of the continuation value is
$F(Q^n)-H^n(u^n)=O(\delta_n)$, and it enters $\Gamma$ linearly through $Q_i\cdot(F-H^n)$. With a linear
payoff, this linear perturbation is converted into an $O(\delta_n)$ gain by moving to the boundary of
$D_i$. With a strongly concave payoff, the discrete maximizer moves only $O(\delta_n)$ from the
continuous one, and the gain is quadratic in that distance.

\ \\
\textbf{Acknowledgements}: Zhenhua Wang is supported by Shandong Excellent Young Scientists Fund Program (Overseas) under grant No. 2025HWYQ–022 and National Natural Science Foundation of China (NSFC) under grant No.12501659.

\end{document}